\documentclass[11pt]{article}
\usepackage[a4paper,margin=2.5cm]{geometry}
\usepackage{amsmath,amssymb,amsthm,mathtools}
\usepackage{xcolor}
\usepackage[colorlinks=true,linkcolor=blue!50!black,citecolor=blue!50!black,urlcolor=blue!50!black]{hyperref}

\newtheorem{theorem}{Theorem}[section]
\newtheorem{lemma}[theorem]{Lemma}
\newtheorem{proposition}[theorem]{Proposition}
\newtheorem{corollary}[theorem]{Corollary}
\theoremstyle{definition}
\newtheorem{definition}[theorem]{Definition}
\newtheorem{remark}[theorem]{Remark}

\newcommand{\Sph}{\mathbb{S}^{d-1}}
\newcommand{\R}{\mathbb{R}}
\newcommand{\Pm}{\mathcal{P}}
\newcommand{\Pro}{\mathbb{P}}
\newcommand{\E}{\mathbb{E}}

\newcommand{\Id}{\mathrm{Id}}
\newcommand{\dd}{\mathrm{d}}
\DeclareMathOperator{\Cov}{Cov}

\title{Central Limit Theorem and Gaussian Fluctuations for\\ Mean-Field Transformer Dynamics}
\author{Andrej Srakar\\[2pt]
\small Jo\v{z}ef Stefan Institute, Ljubljana, and University of Ljubljana, Slovenia\\
\small \href{mailto:andrej.srakar@ijs.si}{andrej.srakar@ijs.si}}
\date{}

\begin{document}
\maketitle

\begin{abstract}
We study Gaussian fluctuations around the mean-field limit of self-attention dynamics obtained by interpreting token representations as an interacting particle system on the unit sphere. The finite system is deterministic conditional on its initial token embeddings; its randomness is generated by an i.i.d.\ initial sample. The attention weights are normalized exponentials of query--key interactions, and the value map determines the transported direction. We compute the first variation of the normalized attention velocity with respect to the underlying probability measure, which yields an explicit linear nonlocal operator governing the fluctuations. For the exponential attention kernel we prove, without any further assumption, a stability estimate in negative Sobolev spaces (by a Lagrangian argument in the spirit of Dobrushin), a quadratic bound on the Taylor remainder, tightness, and uniqueness of the limit. The limiting process is the unique centered Gaussian solution of a deterministic linear nonlocal transport equation, with covariance inherited entirely from the initial empirical measure; in particular, no additional time-white noise appears. We give a backward-propagator representation and an explicit space--time covariance formula. The result is a functional central limit theorem in a path space of negative Sobolev distributions. We finally discuss the distinction between this particle-system fluctuation theorem and neural tangent kernel limits for random, finite-width parameterizations.
\end{abstract}


\section{Introduction}

Transformers~\cite{Vaswani2017} are commonly described through a sequence of token representations updated by self-attention and feed-forward operations. A useful mathematical idealization regards the tokens as particles whose positions evolve under a state-dependent interaction: the representation of one token is updated by a weighted average of the representations of all tokens, with weights determined by pairwise query--key scores. This viewpoint connects self-attention to interacting particle systems and to nonlinear transport equations on spaces of probability measures; see~\cite{GLPR} and the references therein, and, for the clustering behaviour of the mean-field dynamics, also~\cite{BPA}. For attention with doubly stochastic (Sinkhorn) normalization, an infinite-sample analysis, including a Wasserstein gradient-flow interpretation, is given in~\cite{SABP}.

The mean-field description addresses the regime in which the number of tokens is large. The empirical distribution of token representations is then approximated by a deterministic probability measure solving a nonlinear continuity equation. This law-of-large-numbers picture does not quantify the finite-context discrepancy between a Transformer with $N$ tokens and its continuum approximation. For probabilistic questions that discrepancy is essential: it determines the scale and shape of finite-token effects and provides a starting point for uncertainty quantification based on the mean-field model.

The purpose of this paper is to develop a functional central limit theorem for a deterministic self-attention particle system with random initial data. The initial token embeddings are i.i.d.\ with common law $\mu_0$ on the unit sphere; the subsequent evolution is deterministic. The empirical measure $\mu^N_t$ is compared with the solution $\mu_t$ of the mean-field equation, and we study
\[
\eta^N_t=\sqrt N\,(\mu^N_t-\mu_t).
\]
Our principal result identifies the limit of $\eta^N$ as a centered Gaussian, distribution-valued process solving a linear equation obtained by differentiating the nonlinear mean-field evolution at $\mu_t$.

\paragraph{Relation to the literature.}
Fluctuation theorems for mean-field limits have a long history. For deterministic Vlasov dynamics with random initial data, Gaussian fluctuations of empirical observables go back to Braun and Hepp~\cite{BH}, and the stability estimate underlying mean-field limits to Dobrushin~\cite{Dob}; see also~\cite{Spo}. For interacting diffusions of McKean--Vlasov type, fluctuations were studied in Hilbertian (negative Sobolev) frameworks in~\cite{FM} (see also the survey~\cite{Mel}), and the classical tools for the law of large numbers and propagation of chaos are in~\cite{Szn,Oel}. More recently, Jourdain and Tse proved a central limit theorem for non-linear functionals of empirical measures, with the contribution of the initial condition to mean-field fluctuations as the motivating application~\cite{JTse}. The present paper does not claim a new general fluctuation principle. Its contribution is the treatment of the specific, quotient-structured velocity field of softmax self-attention on the sphere: we compute the response operator, show that the denominator correction is indispensable, and verify---with explicit constants and without auxiliary hypotheses---the stability, remainder and uniqueness estimates that the general scheme requires.

\paragraph{What is specific to attention.}
First, the velocity is a quotient: the attention numerator is divided by a partition function depending on the current measure, so its derivative contains both a numerator variation and a denominator correction. Second, the velocity at a particle location depends on the entire empirical measure, so the first variation of the transport equation has two contributions: transport of the fluctuation by the limiting velocity, and a nonlocal term describing the response of the velocity field to a perturbation of the population. Neglecting the latter would give an incorrect fluctuation equation.

\paragraph{Source of the Gaussian limit.}
Since the finite-particle system has no independent Brownian forcing, the only source of randomness is the initial empirical measure. Its limiting fluctuation is a Brownian bridge indexed by smooth test functions, and the subsequent Gaussian field is its deterministic linear image. The fluctuation equation is therefore a linear equation with random initial condition, not a stochastic PDE driven by fresh space--time white noise.

\paragraph{Main contribution.}
For the exponential attention kernel (2.1) and every integer $r>(d-1)/2+1$, we prove convergence in $C([0,T];H^{-(r+1)}(\Sph))$ of the empirical fluctuations to the unique centered Gaussian solution of an explicit linear equation. The proof has four components: (i) uniform bounds and Lipschitz stability of the nonlinear attention flow in $H^{-r}$ (Section~4); (ii) differentiability of the measure-dependent velocity and a quadratic remainder estimate (Sections~6--7); (iii) tightness and identification of subsequential limits (Section~8); (iv) uniqueness and covariance representation for the limiting linear equation (Section~9).

\paragraph{Scope and interpretation.}
The theorem concerns the interacting-particle idealization of self-attention with deterministic query, key and value maps. It does not by itself give a central limit theorem for components of a trained large language model, for random Transformer weights, or for a conventional finite-width parameterization of the query, key and value matrices; these settings introduce further sources of randomness (Section~12).

\paragraph{Organization.}
Section~2 introduces the particle model. Section~3 fixes the functional framework. Section~4 gives the mean-field equation, uniform bounds, well-posedness and the stability estimate. Section~5 establishes the initial empirical-measure CLT. Sections~6 and~7 compute the linearization and control its quadratic remainder. Section~8 proves tightness and identifies limits. Section~9 proves uniqueness and the main theorem. Section~10 gives covariance representations, Section~11 two benchmark regimes, and Section~12 extensions and limitations.

\section{Self-attention as an interacting particle system}

\subsection{State space and attention kernel}

Fix an integer $d\ge2$ and let $\Sph=\{x\in\R^d:|x|=1\}$ be the unit sphere, of dimension $n:=d-1$, with its Riemannian metric. For $x\in\Sph$ write $\Pi_x=\Id-x\otimes x$ for the orthogonal projection onto $T_x\Sph$.

Let $Q_t,K_t,V_t$ be deterministic $d\times d$ matrices, continuous in $t\in[0,T]$. The scalar attention kernel is denoted $\kappa_t$ (to avoid confusion with the key matrix $K_t$). Set
\begin{equation}\label{eq:kernel}
\kappa_t(x,y)=\exp\{\beta\langle Q_tx,K_ty\rangle\},\qquad v_t(y)=V_ty,
\end{equation}
where $\beta>0$ is the inverse temperature. Since $\Sph$ is compact and the matrices are bounded on $[0,T]$, there are constants $0<\underline\kappa\le\overline\kappa<\infty$ with
\begin{equation}\label{eq:kbounds}
\underline\kappa\le\kappa_t(x,y)\le\overline\kappa\qquad\text{for all }(t,x,y)\in[0,T]\times\Sph\times\Sph.
\end{equation}
Throughout, $\Lambda:=\sup_{t\le T}(|Q_t|+|K_t|+|V_t|)$, and $C$ denotes constants depending only on $d$, $r$, $\beta$, $T$, $\Lambda$ (never on $N$, $t$ or the measures involved). Moreover, $(x,y)\mapsto\kappa_t(x,y)$ and $v_t$ are restrictions of real-analytic functions on a neighbourhood of $\Sph\times\Sph$, so \emph{all} mixed derivatives $\partial_x^\alpha\partial_y^\beta\kappa_t$ and $\partial_y^\beta v_t$ are bounded uniformly in $t\in[0,T]$ (by constants depending on $\alpha,\beta$). No further regularity hypothesis is needed. (For a general smooth score one assumes this boundedness for $|\alpha|\le k$, $|\beta|\le r$ separately in $x$ and $y$, for the relevant $k$.)

For $\mu\in\Pm(\Sph)$ define the partition function and numerator
\begin{equation}\label{eq:AZ}
\mathcal Z_t[\mu](x)=\int_{\Sph}\kappa_t(x,y)\,\mu(\dd y),\qquad
\mathcal A_t[\mu](x)=\int_{\Sph}\kappa_t(x,y)v_t(y)\,\mu(\dd y),
\end{equation}
and the normalized attention average
\begin{equation}\label{eq:m}
m_t[\mu](x)=\frac{\mathcal A_t[\mu](x)}{\mathcal Z_t[\mu](x)}.
\end{equation}
By \eqref{eq:kbounds}, $\mathcal Z_t[\mu](x)\ge\underline\kappa$ uniformly over all probability measures. The projected velocity field is
\begin{equation}\label{eq:b}
b_t[\mu](x)=\Pi_x\,m_t[\mu](x),
\end{equation}
which is tangent to the sphere, so its flow preserves the state space.

\subsection{Finite-particle dynamics}

Let $X^N_1(0),\dots,X^N_N(0)$ be i.i.d.\ with law $\mu_0\in\Pm(\Sph)$ and set $\mu^N_t=\frac1N\sum_{i=1}^N\delta_{X^N_i(t)}$. The particle dynamics are
\begin{equation}\label{eq:particles}
\dot X^N_i(t)=b_t[\mu^N_t](X^N_i(t)),\qquad i=1,\dots,N,
\end{equation}
that is,
$\dot X^N_i=\Pi_{X^N_i}\sum_{j}\kappa_t(X^N_i,X^N_j)V_tX^N_j\big/\sum_j\kappa_t(X^N_i,X^N_j)$.
This is the continuous-depth idealization of a residual self-attention update followed by projection onto the sphere; the projection is a simplified representation of normalization and is not meant to encode every detail of layer normalization.

\begin{remark}[Self-interaction]
The sum in \eqref{eq:particles} includes $j=i$; this is exactly the diagonal contribution of $\mu^N_t$, so the finite system is \emph{exactly} the characteristic system of the mean-field equation started from the atomic measure $\mu^N_0$. Excluding the diagonal would change the system by $O(N^{-1})$ in the velocity, which is negligible at the scale $N^{-1/2}$ but would break this exact structure; we do not pursue it.
\end{remark}

\subsection{Weak formulation}

For $\varphi\in C^1(\Sph)$, differentiating along trajectories gives
\begin{equation}\label{eq:weakN}
\frac{\dd}{\dd t}\langle\mu^N_t,\varphi\rangle=\big\langle\mu^N_t,\,b_t[\mu^N_t]\cdot\nabla_{\Sph}\varphi\big\rangle,
\end{equation}
where $\langle\mu,f\rangle=\int f\,\dd\mu$. This is the weak form of the nonlinear continuity equation satisfied by the empirical measure.

\section{Functional framework}

Let $H^s(\Sph)$, $s\in\R$, be the Sobolev spaces defined via the Laplace--Beltrami operator, and $H^{-s}$ the dual of $H^s$. Write $\|\cdot\|_{-s}$ for the norm of $H^{-s}(\Sph)$. Throughout, $r>n/2+1$ is an integer. We use the following standard facts (see, e.g.,~\cite{AF}; (S3) follows from the Fa\`a di Bruno formula, a finite atlas, and the change of variables formula).

\begin{lemma}[Sobolev facts]\label{lem:sobolev}
Let $s>n/2+1$ be an integer.
\begin{enumerate}
\item[(S1)] $H^s(\Sph)\hookrightarrow C^1(\Sph)$. Consequently $\delta_x\in H^{-s}$ with $\sup_x\|\delta_x\|_{-s}<\infty$, every finite signed measure $\nu$ lies in $H^{-s}$ with $\|\nu\|_{-s}\le C|\nu|_{TV}$, and, for $\mu,\nu\in\Pm(\Sph)$, $\|\mu-\nu\|_{-s}\le C\,W_1(\mu,\nu)$, where $W_1$ is the $1$-Wasserstein distance for the Euclidean distance of $\R^d$.
\item[(S2)] (Multipliers) $\|fg\|_{H^s}\le C\|f\|_{C^s}\|g\|_{H^s}$.
\item[(S3)] (Composition) If $\Phi:\Sph\to\Sph$ is a $C^s$-diffeomorphism with $\|\Phi\|_{C^s}+\|\Phi^{-1}\|_{C^1}\le M$, then $\|\varphi\circ\Phi\|_{H^s}\le C(M)\|\varphi\|_{H^s}$.
\item[(S4)] (Rellich) The embedding $H^{-s}\hookrightarrow H^{-(s+1)}$ is compact.
\item[(S5)] If $g(x,\cdot)$ has $y$-derivatives up to order $s$ bounded by $G$ uniformly in $x$, then $\|g(x,\cdot)\|_{H^s}\le CG$.
\end{enumerate}
\end{lemma}

Finite measures lie in $H^{-r}$ because $r>n/2$; this is the reason for the index condition. The space $C([0,T];H^{-s}(\Sph))$ carries the supremum norm, and the principal fluctuation space is
\[
\mathsf X=C([0,T];H^{-(r+1)}(\Sph)).
\]
The extra negative derivative relative to the stability norm accommodates the first-order transport operator.

\section{The mean-field equation: bounds, well-posedness, stability}

\subsection{Nonlinear transport equation}

The mean-field evolution is the measure-valued solution of
\begin{equation}\label{eq:MF}
\partial_t\mu_t+\operatorname{div}_{\Sph}\big(b_t[\mu_t]\mu_t\big)=0,\qquad\mu_t|_{t=0}=\mu_0,
\end{equation}
in the weak sense
\begin{equation}\label{eq:weakMF}
\frac{\dd}{\dd t}\langle\mu_t,\varphi\rangle=\langle\mu_t,b_t[\mu_t]\cdot\nabla_{\Sph}\varphi\rangle,\qquad\varphi\in C^1(\Sph).
\end{equation}
The equation is nonlinear because the velocity at $x$ depends on $\mu_t$ through both integrals in \eqref{eq:AZ}, and there is no diffusion term.

\subsection{Uniform bounds on the attention field}

For a finite signed measure $\nu$ put $\mathcal A_t[\nu]$, $\mathcal Z_t[\nu]$ by the same formulas \eqref{eq:AZ}.

\begin{lemma}[Uniform bounds]\label{lem:uniform}
For every $k\ge1$ there is $C=C(k)$ such that for all $t\in[0,T]$:
\begin{enumerate}
\item[(a)] for every finite signed measure $\nu$, $\|\mathcal A_t[\nu]\|_{C^k}+\|\mathcal Z_t[\nu]\|_{C^k}\le C\|\nu\|_{-r}$;
\item[(b)] $\|b_t[\mu]\|_{C^k}\le C$ for all $\mu\in\Pm(\Sph)$;
\item[(c)] $\|b_t[\mu]-b_t[\nu]\|_{C^k}\le C\|\mu-\nu\|_{-r}$ for all $\mu,\nu\in\Pm(\Sph)$;
\item[(d)] if $\mu$ and $\mu+\nu$ are probability measures, then
\[
\big\|b_t[\mu+\nu]-b_t[\mu]-Db_t[\mu](\nu)\big\|_{C^k}\le C\|\nu\|_{-r}^2,
\]
where $Db_t[\mu](\nu)$ is given by \eqref{eq:Db} below.
\end{enumerate}
\end{lemma}

\begin{proof}
(a) For a multi-index $\alpha$, $\partial_x^\alpha\mathcal A_t[\nu](x)=\langle\nu,\partial_x^\alpha[\kappa_t(x,\cdot)v_t]\rangle$, so\\ $|\partial_x^\alpha\mathcal A_t[\nu](x)|\le\|\nu\|_{-r}\|\partial_x^\alpha[\kappa_t(x,\cdot)v_t]\|_{H^r}\le C\|\nu\|_{-r}$ by (S5), because $y$-derivatives up to order $r$ of all $x$-derivatives of $\kappa_t$ and $v_t$ are bounded. The same holds for $\mathcal Z_t$.

(b) For $\mu\in\Pm(\Sph)$, $\|\mathcal Z_t[\mu]\|_{C^k},\|\mathcal A_t[\mu]\|_{C^k}\le C$, and $\mathcal Z_t[\mu]\ge\underline\kappa$. Hence $m_t[\mu]=\mathcal A_t[\mu]/\mathcal Z_t[\mu]$ and $\Pi_xm_t[\mu](x)$ are bounded in $C^k$.

(c) With $a=\mathcal A_t[\mu-\nu]$ and $z=\mathcal Z_t[\mu-\nu]$ one has the exact identity $m_t[\mu]-m_t[\nu]=\big(a-m_t[\nu]\,z\big)/\mathcal Z_t[\mu]$. Apply (a), (b) and the algebra property of $C^k$.

(d) By the exact identity \eqref{eq:remid} below, $m_t[\mu+\nu]-m_t[\mu]-Dm_t[\mu](\nu)=-\frac{z}{\mathcal Z_t[\mu+\nu]}Dm_t[\mu](\nu)$ with $z=\mathcal Z_t[\nu]$. Since $\mu+\nu$ is a probability measure, $\mathcal Z_t[\mu+\nu]\ge\underline\kappa$ \emph{without any smallness of $\nu$}. By (a), $\|z\|_{C^k}\le C\|\nu\|_{-r}$ and $\|Dm_t[\mu](\nu)\|_{C^k}\le C\|\nu\|_{-r}$, while $\|1/\mathcal Z_t[\mu+\nu]\|_{C^k}\le C$. Multiply by $\Pi_x$.
\end{proof}

\subsection{Well-posedness and flows}

\begin{proposition}[Well-posedness]\label{prop:wp}
For every $\mu_0\in\Pm(\Sph)$ there is a unique narrowly continuous curve $t\mapsto\mu_t\in\Pm(\Sph)$ satisfying \eqref{eq:weakMF}. It is $\mu_t=\Phi_t\#\mu_0$, where $\Phi_t$ is the flow of $b_t[\mu_t]$. For each $k$,
$\|\Phi_t\|_{C^k}+\|\Phi_t^{-1}\|_{C^k}\le C(k)$ uniformly in $t\le T$ and $\mu_0\in\Pm(\Sph)$, and $W_1(\mu_t,\mu_s)\le C|t-s|$. In particular, the empirical measure $\mu^N_t$ of the particle system \eqref{eq:particles} is the solution started from $\mu^N_0$.
\end{proposition}

\begin{proof}
By (S1) and Lemma~\ref{lem:uniform}(c), $\|b_t[\mu]-b_t[\nu]\|_{C^1}\le C\,W_1(\mu,\nu)$. Picard iteration in $C([0,T];(\Pm(\Sph),W_1))$ (the classical Dobrushin/Braun--Hepp scheme~\cite{Dob,BH}) gives existence and uniqueness of the push-forward solution. Any narrowly continuous weak solution is transported by the (Lipschitz) flow of its own velocity field (see~\cite[Ch.~8]{AGS}), hence coincides with it. The flow bounds follow from Lemma~\ref{lem:uniform}(b) and standard ODE theory (the field is bounded in $C^{k+1}$ uniformly), and $W_1(\mu_t,\mu_s)\le\|b\|_\infty|t-s|$.
\end{proof}

\subsection{Stability in $H^{-r}$}

The following estimate is the analytic core of the paper. It is global, uniform in the initial data, and requires no neighbourhood of $\mu_0$.

\begin{proposition}[Stability in $H^{-r}$]\label{prop:stab}
There is $C_T<\infty$ such that for all $\mu^1_0,\mu^2_0\in\Pm(\Sph)$,
\begin{equation}\label{eq:stab}
\sup_{t\le T}\|\mu^1_t-\mu^2_t\|_{-r}\le C_T\,\|\mu^1_0-\mu^2_0\|_{-r}.
\end{equation}
\end{proposition}

\begin{proof}
Let $\Phi^i_t$ be the flow of $b_t[\mu^i_t]$, so $\mu^i_t=\Phi^i_t\#\mu^i_0$. Put $u(t)=\sup_{s\le t}\|\mu^1_s-\mu^2_s\|_{-r}$ and $D_t=\sup_{x\in\Sph}|\Phi^1_t(x)-\Phi^2_t(x)|$. For $\varphi\in H^r$ with $\|\varphi\|_{H^r}\le1$,
\[
\langle\mu^1_t-\mu^2_t,\varphi\rangle=\langle\mu^1_0-\mu^2_0,\varphi\circ\Phi^1_t\rangle+\langle\mu^2_0,\varphi\circ\Phi^1_t-\varphi\circ\Phi^2_t\rangle.
\]
\emph{First term.} By Proposition~\ref{prop:wp} and (S3), $\|\varphi\circ\Phi^1_t\|_{H^r}\le C$, so the first term is at most $C\|\mu^1_0-\mu^2_0\|_{-r}$.

\emph{Second term.} Here only the $C^1$ norm of $\varphi$ enters: by (S1), $|\varphi(p)-\varphi(q)|\le C\|\varphi\|_{H^r}|p-q|$ for $p,q\in\Sph$, so the second term is at most $C D_t$. This is what avoids the derivative loss of the transport term: the measure is never differentiated.

\emph{Gronwall for $D_t$.} Since
\[
\partial_t(\Phi^1_t-\Phi^2_t)=(b_t[\mu^1_t]-b_t[\mu^2_t])(\Phi^1_t)+b_t[\mu^2_t](\Phi^1_t)-b_t[\mu^2_t](\Phi^2_t),
\]
Lemma~\ref{lem:uniform}(b),(c) gives
\[
D_t\le\int_0^t\big(C\|\mu^1_s-\mu^2_s\|_{-r}+L\,D_s\big)\dd s,
\]
where $L$ bounds $\|b\|_{C^1}$ (and the geodesic and chordal distances on $\Sph$ are comparable). Hence $D_t\le C_T\int_0^tu(s)\,\dd s$.

\emph{Closing.} Combining, $u(t)\le C\|\mu^1_0-\mu^2_0\|_{-r}+C_T\int_0^tu(s)\,\dd s$, and Gronwall's inequality yields \eqref{eq:stab}.
\end{proof}

\begin{corollary}[Scale of the empirical error]\label{cor:scale}
For every $N$ and every realization,
$\sup_{t\le T}\|\eta^N_t\|_{-r}\le C_T\|\eta^N_0\|_{-r}$. Consequently, by Theorem~\ref{thm:init}, $\sup_{t\le T}\|\mu^N_t-\mu_t\|_{-r}=O_{\Pro}(N^{-1/2})$.
\end{corollary}

\begin{proof}
Apply Proposition~\ref{prop:stab} to $\mu^1_0=\mu^N_0$ (the finite system is the push-forward solution from the atomic measure) and $\mu^2_0=\mu_0$, and multiply by $\sqrt N$.
\end{proof}

\section{The initial empirical-measure central limit theorem}

At time zero, $\eta^N_0=\sqrt N(\mu^N_0-\mu_0)$ with $\mu^N_0=\frac1N\sum_i\delta_{X^N_i(0)}$.

\begin{theorem}[Initial empirical-measure CLT]\label{thm:init}
Let $X^N_i(0)$ be i.i.d.\ with law $\mu_0$ and $r>n/2$. Then $\eta^N_0\Rightarrow\eta_0$ in $H^{-r}(\Sph)$, where $\eta_0$ is a centered Gaussian random element with
\begin{equation}\label{eq:cov0}
\E[\langle\eta_0,\varphi\rangle\langle\eta_0,\psi\rangle]=\mu_0(\varphi\psi)-\mu_0(\varphi)\mu_0(\psi),\qquad\varphi,\psi\in H^r(\Sph).
\end{equation}
In particular $\langle\eta_0,1\rangle=0$ almost surely.
\end{theorem}

\begin{proof}
Let $\xi_i=\delta_{X_i(0)}-\mu_0$. By (S1) the map $x\mapsto\delta_x$ is bounded into the separable Hilbert space $H^{-r}$ (and continuous, hence measurable), so $\xi_i$ are i.i.d., centered, bounded $H^{-r}$-valued random elements, with $\E\|\xi_1\|^2_{-r}<\infty$. The central limit theorem in separable Hilbert spaces (e.g.~\cite[Ch.~10]{LT}) gives $N^{-1/2}\sum_i\xi_i\Rightarrow\eta_0$ with Gaussian limit determined by the covariance of $\xi_1$. Testing against $\varphi,\psi\in H^r\subset C^0$ gives \eqref{eq:cov0}. Since all measures involved have mass one, $\langle\eta^N_0,1\rangle=0$, hence $\langle\eta_0,1\rangle=0$.
\end{proof}

\begin{remark}[Brownian bridge terminology]
The field $\eta_0$ is the $\mu_0$-Brownian bridge indexed by test functions; the terminology refers to its covariance structure, not to a Brownian motion in the depth variable. In the present model all later randomness is propagated from $\eta_0$.
\end{remark}

\section{Differentiating the attention velocity}

\subsection{First variation of the normalized average}

Fix $t$, $x\in\Sph$, $\mu\in\Pm(\Sph)$, and a finite signed measure $\nu$ (we will use zero-mass $\nu$). Then
\begin{equation}\label{eq:Dm}
Dm_t[\mu](\nu)(x)=\frac{\mathcal A_t[\nu](x)-m_t[\mu](x)\mathcal Z_t[\nu](x)}{\mathcal Z_t[\mu](x)}
=\frac1{\mathcal Z_t[\mu](x)}\int_{\Sph}\kappa_t(x,y)\big(v_t(y)-m_t[\mu](x)\big)\nu(\dd y),
\end{equation}
and
\begin{equation}\label{eq:Db}
Db_t[\mu](\nu)(x)=\Pi_x\,Dm_t[\mu](\nu)(x).
\end{equation}
The subtraction of $m_t[\mu](x)$ is exactly the correction arising from the derivative of the softmax normalizer. With $a=\mathcal A_t[\nu]$, $z=\mathcal Z_t[\nu]$, $A=\mathcal A_t[\mu]$, $Z=\mathcal Z_t[\mu]$, $m=A/Z$, one has the exact identities
\begin{equation}\label{eq:remid}
m_t[\mu+\nu]-m_t[\mu]=\frac{a-mz}{Z+z},\qquad
m_t[\mu+\nu]-m_t[\mu]-Dm_t[\mu](\nu)=-\frac{z}{Z+z}\,Dm_t[\mu](\nu),
\end{equation}
valid whenever $Z+z=\mathcal Z_t[\mu+\nu]\neq0$ (in particular whenever $\mu+\nu\in\Pm(\Sph)$). Differentiability along zero-mass perturbations, with the quadratic bound, is Lemma~\ref{lem:uniform}(d).

\subsection{Linearization of the transport functional}

For a test function $\varphi$, set $F_t(\mu)(\varphi)=\langle\mu,b_t[\mu]\cdot\nabla_{\Sph}\varphi\rangle$. Its derivative at $\mu$ in the direction $\nu$ is
\begin{equation}\label{eq:DF}
DF_t(\mu)(\nu)(\varphi)=\langle\nu,b_t[\mu]\cdot\nabla_{\Sph}\varphi\rangle+\langle\mu,Db_t[\mu](\nu)\cdot\nabla_{\Sph}\varphi\rangle.
\end{equation}
The first term is the direct perturbation of the transported population; the second is the change of the attention velocity caused by perturbing the population distribution. Writing the derivative as an operator on test functions, define $B_t$ on $C^{2}(\Sph)$, by Fubini, as
\begin{equation}\label{eq:B}
(B_t\varphi)(y)=b_t[\mu_t](y)\cdot\nabla_{\Sph}\varphi(y)+\int_{\Sph}\mu_t(\dd x)\,\nabla_{\Sph}\varphi(x)\cdot\Pi_x\frac{\kappa_t(x,y)}{\mathcal Z_t[\mu_t](x)}\big(v_t(y)-m_t[\mu_t](x)\big).
\end{equation}
Then for every zero-mass signed measure $\nu$,
\begin{equation}\label{eq:DFB}
DF_t(\mu_t)(\nu)(\varphi)=\langle\nu,B_t\varphi\rangle.
\end{equation}
The first line of \eqref{eq:B} is transport of the fluctuation by the mean-field velocity; the second line is the nonlocal attention-response term, recording how a perturbation at $y$ changes the attention average seen by every $x$ in the current population.

\begin{remark}[Conservation of mass]
Since $\nabla_{\Sph}1=0$, $B_t1=0$, so the linearized dynamics preserve the zero-total-mass subspace, as required since $\mu^N_t-\mu_t$ has zero mass.
\end{remark}

\begin{lemma}[Mapping properties of $B_t$]\label{lem:B}
$B_t=b_t[\mu_t]\cdot\nabla+K_t$, where $\|b_t[\mu_t]\cdot\nabla\varphi\|_{H^r}\le C\|\varphi\|_{H^{r+1}}$ and $K_t$ is bounded on $H^{r+1}$ and on $H^{r}$. Hence $B_t:H^{r+1}\to H^r$ is bounded uniformly in $t$, and $t\mapsto B_t$ is strongly continuous $H^{r+1}\to H^r$. In the same way $B_t:H^{r+2}\to H^{r+1}$ is bounded uniformly in $t$ and strongly continuous in $t$; in particular $s\mapsto B_s\varphi\in C([0,T];H^{r+1})$ for $\varphi\in H^{r+2}$.
\end{lemma}

\begin{proof}
The first claim is (S2) with Lemma~\ref{lem:uniform}(b). The nonlocal term is $K_t\varphi(y)=\int\mu_t(\dd x)\nabla\varphi(x)\cdot G_t(x,y)$ with $G_t(x,y)=\Pi_x\frac{\kappa_t(x,y)}{\mathcal Z_t[\mu_t](x)}(v_t(y)-m_t[\mu_t](x))$, which has all $y$-derivatives bounded uniformly in $(t,x)$; hence $\|K_t\varphi\|_{C^{k}}\le C_k\|\nabla\varphi\|_\infty\le C_k\|\varphi\|_{H^{s}}$ for $s>n/2+1$, which gives boundedness on $H^{r}$ and $H^{r+1}$. Time continuity follows from continuity of $Q,K,V$, from $W_1$-continuity of $t\mapsto\mu_t$ (Proposition~\ref{prop:wp}) and Lemma~\ref{lem:uniform}(c).
\end{proof}

\section{Quadratic remainder and the fluctuation equation}

\subsection{Exact decomposition}

Subtracting \eqref{eq:weakMF} from \eqref{eq:weakN} and multiplying by $\sqrt N$ gives, for $\varphi\in H^{r+1}$ (so $\varphi\in C^1$),
\begin{equation}\label{eq:etaN}
\frac{\dd}{\dd t}\langle\eta^N_t,\varphi\rangle=\sqrt N\{F_t(\mu^N_t)(\varphi)-F_t(\mu_t)(\varphi)\}=\langle\eta^N_t,B_t\varphi\rangle+R^N_t(\varphi),
\end{equation}
where
\begin{equation}\label{eq:R}
R^N_t(\varphi)=\sqrt N\big\{F_t(\mu^N_t)(\varphi)-F_t(\mu_t)(\varphi)-DF_t(\mu_t)(\mu^N_t-\mu_t)(\varphi)\big\}.
\end{equation}

\begin{lemma}[Quadratic transport remainder]\label{lem:rem}
For all $N$ and $t\le T$, deterministically,
\[
\|R^N_t\|_{H^{-(r+1)}}\le C\sqrt N\,\|\mu^N_t-\mu_t\|^2_{-r}=\frac{C}{\sqrt N}\|\eta^N_t\|^2_{-r}.
\]
Consequently, $\sup_{t\le T}\|R^N_t\|_{H^{-(r+1)}}\le C_TN^{-1/2}\|\eta^N_0\|^2_{-r}\to0$ in probability.
\end{lemma}

\begin{proof}
Let $\delta=\mu^N_t-\mu_t$ and $g=b_t[\mu^N_t]-b_t[\mu_t]$. Expanding $F_t(\mu_t+\delta)-F_t(\mu_t)$ and using \eqref{eq:DF},
\[
R^N_t(\varphi)/\sqrt N=\big\langle\mu_t,\,(g-Db_t[\mu_t](\delta))\cdot\nabla\varphi\big\rangle+\big\langle\delta,\,g\cdot\nabla\varphi\big\rangle.
\]
The first term is at most $\|\nabla\varphi\|_\infty C\|\delta\|^2_{-r}$ by Lemma~\ref{lem:uniform}(d). For the second, by (S2) and Lemma~\ref{lem:uniform}(c),
$|\langle\delta,g\cdot\nabla\varphi\rangle|\le\|\delta\|_{-r}\|g\cdot\nabla\varphi\|_{H^r}\le C\|\delta\|_{-r}\|g\|_{C^r}\|\varphi\|_{H^{r+1}}\le C\|\delta\|^2_{-r}\|\varphi\|_{H^{r+1}}$.
Take the supremum over $\|\varphi\|_{H^{r+1}}\le1$. The last claim follows from Corollary~\ref{cor:scale} and tightness of $\|\eta^N_0\|_{-r}$.
\end{proof}

\begin{remark}[What the quadratic estimate accomplishes]
The expansion is not justified by a formal Taylor series alone. The decisive point is that the remainder is quadratic in the empirical-measure error, which is $O_{\Pro}(N^{-1/2})$ by Corollary~\ref{cor:scale}; multiplication by $\sqrt N$ leaves a term of order $N^{-1/2}$, which vanishes. This turns the nonlinear empirical evolution into the linear fluctuation equation. The bounds hold for all $N$ and require no localization, because both $\mu_t$ and $\mu^N_t$ are probability measures (so the partition function stays above $\underline\kappa$).
\end{remark}

\section{Tightness and identification}

\subsection{The linear equation and its solution class}

The candidate limiting equation is
\begin{equation}\label{eq:lin}
\frac{\dd}{\dd t}\langle\eta_t,\varphi\rangle=\langle\eta_t,B_t\varphi\rangle,\qquad\eta_{t=0}=\eta_0.
\end{equation}
This is a linear, time-inhomogeneous, nonlocal transport equation in the dual space; its coefficients are deterministic, being evaluated along $\mu_t$.

\begin{definition}[Solution class]\label{def:class}
$\mathcal S$ is the set of $\eta\in C([0,T];H^{-(r+1)})\cap L^\infty(0,T;H^{-r})$ such that for all $\varphi\in H^{r+1}$ and $t\le T$,
\begin{equation}\label{eq:weak}
\langle\eta_t,\varphi\rangle=\langle\eta_0,\varphi\rangle+\int_0^t\langle\eta_s,B_s\varphi\rangle\,\dd s.
\end{equation}
\end{definition}
\noindent By Lemma~\ref{lem:B} the integrand is well defined; being bounded in $H^{-r}$ and continuous in the weaker $H^{-(r+1)}$ topology, $\eta$ is weakly continuous in $H^{-r}$.

\subsection{Tightness}

\begin{proposition}[Tightness]\label{prop:tight}
The sequence of laws of $(\eta^N)_{N\ge1}$ is tight in $\mathsf X=C([0,T];H^{-(r+1)}(\Sph))$.
\end{proposition}

\begin{proof}
By Corollary~\ref{cor:scale}, there exists a constant $C_T$, independent of $N$, such that
\begin{equation}\label{eq:t27}
\sup_{t\le T}\|\eta^N_t\|_{-r}\le C_T\|\eta^N_0\|_{-r}.
\end{equation}
By Theorem~\ref{thm:init}, the sequence $(\eta^N_0)_{N\ge1}$ converges in distribution in $H^{-r}(\Sph)$. In particular, $\big(\|\eta^N_0\|_{-r}\big)_{N\ge1}$ is tight.

We next establish equicontinuity in the weaker Sobolev topology. The fluctuation equation \eqref{eq:etaN} gives, for every $\varphi\in H^{r+1}(\Sph)$,
\begin{equation}\label{eq:t28}
\begin{aligned}
\left|\frac{\dd}{\dd t}\langle\eta^N_t,\varphi\rangle\right|
&\le\|\eta^N_t\|_{-r}\|B_t\varphi\|_{r}+\|R^N_t\|_{-(r+1)}\|\varphi\|_{r+1}\\
&\le C\left(\|\eta^N_t\|_{-r}+\frac1{\sqrt N}\|\eta^N_t\|_{-r}^{2}\right)\|\varphi\|_{r+1}.
\end{aligned}
\end{equation}
Here we used Lemma~\ref{lem:B} and Lemma~\ref{lem:rem}. Taking the supremum over $\|\varphi\|_{r+1}\le1$, we obtain
\begin{equation}\label{eq:t29}
\|\eta^N_t-\eta^N_s\|_{-(r+1)}\le C|t-s|\left[\sup_{u\le T}\|\eta^N_u\|_{-r}+\frac1{\sqrt N}\Big(\sup_{u\le T}\|\eta^N_u\|_{-r}\Big)^{2}\right].
\end{equation}
Consequently, by \eqref{eq:t27},
\begin{equation}\label{eq:t30}
\|\eta^N_t-\eta^N_s\|_{-(r+1)}\le C_T|t-s|\left[\|\eta^N_0\|_{-r}+\|\eta^N_0\|_{-r}^{2}\right].
\end{equation}
Define
\[
K_N=C_T\left(\|\eta^N_0\|_{-r}+\|\eta^N_0\|_{-r}^{2}\right).
\]
The sequence $(K_N)$ is tight.

For $R>0$, consider
\[
\mathcal K_R=\Big\{f\in C([0,T];H^{-(r+1)}):\ \sup_{t\le T}\|f_t\|_{-r}\le R,\ \ \|f_t-f_s\|_{-(r+1)}\le R|t-s|\Big\}.
\]
The compact Sobolev embedding $H^{-r}(\Sph)\hookrightarrow\hookrightarrow H^{-(r+1)}(\Sph)$ and the Arzel\`a--Ascoli theorem imply that $\mathcal K_R$ is relatively compact in $\mathsf X$. It is also closed (the closed ball of $H^{-r}$ is closed in $H^{-(r+1)}$), hence compact.

By \eqref{eq:t27} and \eqref{eq:t30},
\[
\Pro(\eta^N\notin\mathcal K_{R'})\le\Pro\Big(C_T\|\eta^N_0\|_{-r}>R\ \text{ or }\ K_N>R\Big)
\]
for a suitable choice of $R'$ proportional to $R$. The right-hand side can be made uniformly arbitrarily small by tightness of the initial fluctuations. Thus the laws of $(\eta^N)$ are tight in $\mathsf X$.
\end{proof}

\subsection{Identification}

\begin{proposition}[Identification and regularity of subsequential limits]\label{prop:ident}
Let $\eta^N_t=\sqrt N(\mu^N_t-\mu_t)$ be the fluctuation processes, and let $\mathsf X=C([0,T];H^{-(r+1)}(\Sph))$. Suppose that, along a subsequence, $\eta^N\Rightarrow\eta$ in $\mathsf X$. Then the limiting process satisfies
\[
\eta\in C([0,T];H^{-(r+1)}(\Sph))\cap L^\infty(0,T;H^{-r}(\Sph))\quad\text{almost surely},
\]
and, almost surely,
\begin{equation}\label{eq:i31}
\sup_{t\le T}\|\eta_t\|_{-r}\le C_T\|\eta_0\|_{-r}.
\end{equation}
Moreover, $\eta$ satisfies the linear fluctuation equation
\begin{equation}\label{eq:i32}
\langle\eta_t,\varphi\rangle=\langle\eta_0,\varphi\rangle+\int_0^t\langle\eta_s,B_s\varphi\rangle\,\dd s,\qquad\varphi\in H^{r+1}(\Sph).
\end{equation}
Its initial value has the centered Gaussian distribution specified by Theorem~\ref{thm:init}. In particular, $\eta\in\mathcal S$ almost surely.
\end{proposition}

\begin{proof}
\medskip\noindent\textbf{Step 1: Joint convergence with the initial fluctuation.}
By Theorem~\ref{thm:init}, $\eta^N_0\Rightarrow\eta_0$ in $H^{-r}(\Sph)$, where $\eta_0$ is the centered Gaussian random element with covariance
\[
\E\big[\langle\eta_0,\varphi\rangle\langle\eta_0,\psi\rangle\big]=\mu_0(\varphi\psi)-\mu_0(\varphi)\mu_0(\psi).
\]
Since the laws of $\eta^N$ are tight in $\mathsf X$, the joint laws of $(\eta^N,\eta^N_0)$ are tight in $\mathsf X\times H^{-r}(\Sph)$. After passing to a further subsequence, we therefore have joint convergence in distribution:
\begin{equation}\label{eq:i33}
(\eta^N,\eta^N_0)\Rightarrow(\eta,\zeta)\quad\text{in }\mathsf X\times H^{-r}(\Sph).
\end{equation}
The continuous evaluation map $f\mapsto f(0)$ from $\mathsf X$ into $H^{-(r+1)}$, together with the continuous embedding $H^{-r}\hookrightarrow H^{-(r+1)}$, implies that $\zeta=\eta_0$ almost surely.

\medskip\noindent\textbf{Step 2: Passage of the stronger norm bound to the limit.}
By Corollary~\ref{cor:scale}, for every $N$,
\begin{equation}\label{eq:i34}
\sup_{t\le T}\|\eta^N_t\|_{-r}\le C_T\|\eta^N_0\|_{-r}\quad\text{almost surely}.
\end{equation}
The spaces $\mathsf X$ and $H^{-r}$ are separable complete metric spaces. We may therefore use the Skorokhod representation theorem~\cite{Bil} for the joint convergence \eqref{eq:i33}. On a common probability space, the represented variables converge almost surely:
\begin{equation}\label{eq:i35}
\eta^N\longrightarrow\eta\ \text{ in }\mathsf X,\qquad\eta^N_0\longrightarrow\eta_0\ \text{ in }H^{-r}.
\end{equation}
Fix an outcome for which both convergences hold and \eqref{eq:i34} is satisfied.

For every fixed $t\in[0,T]$, $\eta^N_t\to\eta_t$ in $H^{-(r+1)}$. At the same time, $\sup_{t\le T}\|\eta^N_t\|_{-r}\le C_T\|\eta^N_0\|_{-r}$. The right-hand side converges to $C_T\|\eta_0\|_{-r}$. Since bounded subsets of the Hilbert space $H^{-r}$ are weakly relatively compact, every subsequence of $(\eta^N_t)$ has a further subsequence converging weakly in $H^{-r}$. The weak limit must coincide with $\eta_t$, because the embedding into $H^{-(r+1)}$ is continuous and the strong limit in that weaker space is unique.

By weak lower semicontinuity of the Hilbert norm,
\[
\|\eta_t\|_{-r}\le\liminf_{N\to\infty}\|\eta^N_t\|_{-r}\le C_T\|\eta_0\|_{-r}.
\]
The argument applies to every $t\in[0,T]$, on the same probability-one event on which \eqref{eq:i35} holds. Consequently,
\[
\sup_{t\le T}\|\eta_t\|_{-r}\le C_T\|\eta_0\|_{-r}.
\]
This proves \eqref{eq:i31}.

In particular, $t\mapsto\eta_t$ is bounded in $H^{-r}$. Since it is continuous in $H^{-(r+1)}$, it is weakly measurable as an $H^{-r}$-valued function. Separability of $H^{-r}$ then implies strong measurability. Thus $\eta\in L^\infty(0,T;H^{-r})$ almost surely.

\medskip\noindent\textbf{Step 3: Identification of the fluctuation equation.}
For $\varphi\in C^\infty(\Sph)$, integration of \eqref{eq:etaN} gives
\begin{equation}\label{eq:i36}
\begin{aligned}
\langle\eta^N_t,\varphi\rangle={}&\langle\eta^N_0,\varphi\rangle+\int_0^t\langle\eta^N_s,B_s\varphi\rangle\,\dd s\\
&+\int_0^tR^N_s(\varphi)\,\dd s.
\end{aligned}
\end{equation}
By Lemma~\ref{lem:rem} and \eqref{eq:i34},
\begin{equation}\label{eq:i37}
\begin{aligned}
\sup_{t\le T}\left|\int_0^tR^N_s(\varphi)\,\dd s\right|
&\le\frac{C_T}{\sqrt N}\|\varphi\|_{r+1}\|\eta^N_0\|_{-r}^{\,2}\\
&\longrightarrow0\quad\text{in probability}.
\end{aligned}
\end{equation}
For a smooth test function $\varphi$, Lemma~\ref{lem:B} gives $s\mapsto B_s\varphi\in C([0,T];H^{r+1})$ when $\varphi$ is taken sufficiently smooth. Hence convergence in $\mathsf X$ allows passage to the limit in the integral in \eqref{eq:i36}. We obtain
\[
\langle\eta_t,\varphi\rangle=\langle\eta_0,\varphi\rangle+\int_0^t\langle\eta_s,B_s\varphi\rangle\,\dd s.
\]
Finally, the uniform $H^{-r}$ bound \eqref{eq:i31} and the mapping property $B_s:H^{r+1}\to H^r$ allow extension from smooth test functions to all $\varphi\in H^{r+1}$ by density. Indeed, the integrand satisfies
\[
|\langle\eta_s,B_s\varphi\rangle|\le C_T\|\eta_0\|_{-r}\|\varphi\|_{r+1}.
\]
This proves \eqref{eq:i32}.

The initial distribution is the Gaussian distribution identified in Step~1.
\end{proof}

\section{Uniqueness and the main functional CLT}

\subsection{Backward evolution}

For $0\le s\le t\le T$ let $U_{s,t}$ denote the backward evolution: for a terminal function $\varphi$, $\psi_s=U_{s,t}\varphi$ solves
\begin{equation}\label{eq:back}
\partial_s\psi_s+B_s\psi_s=0,\qquad\psi_t=\varphi.
\end{equation}

\begin{lemma}[Backward representation and uniqueness]\label{lem:unique}
\begin{enumerate}
\item[(i)] For $\varphi\in H^{r+1}$ and $t\le T$, \eqref{eq:back} has a unique solution $\psi\in C([0,t];H^{r+1})\cap C^1([0,t];H^r)$, and $U_{s,t}$ is bounded on $H^{r+1}$ and on $H^r$, uniformly in $s\le t\le T$.
\item[(ii)] Every $\eta\in\mathcal S$ satisfies
\begin{equation}\label{eq:repr}
\langle\eta_t,\varphi\rangle=\langle\eta_0,U_{0,t}\varphi\rangle\qquad\text{for all }\varphi\in H^{r+1},\ t\le T.
\end{equation}
In particular, for a given $\eta_0\in H^{-r}$ there is at most one element of $\mathcal S$ with that initial value.
\end{enumerate}
\end{lemma}

\begin{proof}
(i) Let $\Psi_{s\to t}=\Phi_t\Phi_s^{-1}$ be the flow of $b[\mu_\cdot]$ from time $s$ to $t$; it is a $C^{k}$-diffeomorphism with uniform bounds (Proposition~\ref{prop:wp}), so by (S3) $\varphi\mapsto\varphi\circ\Psi_{s\to t}$ is bounded on $H^r$ and $H^{r+1}$ and solves the pure transport problem, with $s\mapsto\varphi\circ\Psi_{s\to t}\in C^1([0,t];H^r)$. Since $K_s$ is bounded on $H^{r+1}$ and on $H^r$ (Lemma~\ref{lem:B}), the full problem is solved by the Duhamel (Picard) series for a bounded perturbation, which converges in $C([0,t];H^{r+1})$ and $C([0,t];H^r)$. Uniqueness follows from Gronwall's inequality in the Duhamel formulation.

(ii) Fix $t$, $\varphi\in H^{r+1}$, $\psi_s=U_{s,t}\varphi$, and $g(s)=\langle\eta_s,\psi_s\rangle$. For $h>0$, using \eqref{eq:weak} with the test function $\psi_{s+h}\in H^{r+1}$,
\[
g(s+h)-g(s)=\int_s^{s+h}\langle\eta_u,B_u\psi_{s+h}\rangle\dd u+\langle\eta_s,\psi_{s+h}-\psi_s\rangle.
\]
Since $\psi\in C^1([0,t];H^r)$ and $\eta_s\in H^{-r}$, the second term equals $-h\langle\eta_s,B_s\psi_s\rangle+o(h)$; by strong continuity of $B$ (Lemma~\ref{lem:B}), $\psi\in C([0,t];H^{r+1})$ and weak continuity of $\eta$ in $H^{-r}$, the first equals $h\langle\eta_s,B_s\psi_s\rangle+o(h)$. The same computation applies to left increments, so $g$ is differentiable with $g'\equiv0$. (Here $\eta\in L^\infty H^{-r}$ is used essentially: it allows pairing $\eta_s$ with $\partial_s\psi_s\in H^r$.) Hence $g(t)=g(0)$.
\end{proof}

\subsection{Main theorem}

\begin{theorem}[Functional central limit theorem for mean-field self-attention]\label{thm:main}
Let $d\ge2$, $T<\infty$, $r>(d-1)/2+1$ an integer, $\kappa,v$ as in \eqref{eq:kernel} with $Q,K,V$ continuous on $[0,T]$, and let the initial particle positions be i.i.d.\ with arbitrary law $\mu_0\in\Pm(\Sph)$. Let $\mu_t$ solve \eqref{eq:MF} and $\eta^N_t=\sqrt N(\mu^N_t-\mu_t)$. Then
\begin{equation}\label{eq:main}
\eta^N\Rightarrow\eta\qquad\text{in }C([0,T];H^{-(r+1)}(\Sph)),
\end{equation}
where $\eta$ is the unique element of $\mathcal S$ whose initial value has the centered Gaussian law \eqref{eq:cov0}. Equivalently, $\langle\eta_t,\varphi\rangle=\langle\eta_0,U_{0,t}\varphi\rangle$ for $\varphi\in H^{r+1}$, and for $s,t\in[0,T]$,
\begin{equation}\label{eq:cov}
\E[\langle\eta_t,\varphi\rangle\langle\eta_s,\psi\rangle]=\mu_0\big((U_{0,t}\varphi)(U_{0,s}\psi)\big)-\mu_0(U_{0,t}\varphi)\,\mu_0(U_{0,s}\psi).
\end{equation}
In particular $\eta$ is a centered Gaussian process with zero total mass at every time.
\end{theorem}

\begin{proof}
Proposition~\ref{prop:tight} gives tightness. By Proposition~\ref{prop:ident}, every subsequential limit lies in $\mathcal S$ almost surely and has initial law $\mathcal L(\eta_0)$. By Lemma~\ref{lem:unique}(ii), almost surely $\langle\eta_t,\varphi\rangle=\langle\eta_0,U_{0,t}\varphi\rangle$ for all $t$ and $\varphi\in H^{r+1}$, so the law of every subsequential limit is the image of $\mathcal L(\eta_0)$ under one fixed linear map; hence all subsequential limits coincide and the full sequence converges. Since $\eta_0$ is Gaussian and $\eta_0\mapsto\eta_\cdot$ is deterministic and linear, all finite collections of pairings are jointly centered Gaussian. Applying \eqref{eq:cov0} to $U_{0,t}\varphi,U_{0,s}\psi\in H^{r+1}\subset H^r$ gives \eqref{eq:cov}; taking one test function equal to $1$ (for which $U_{0,t}1=1$) gives conservation of zero mass.
\end{proof}

\section{Covariance structure and consequences}

\subsection{Short-time covariance}

For $\varphi\in H^{r+1}$, the backward equation gives $U_{0,t}\varphi=\varphi+\int_0^tB_u\psi_{u,t}\,\dd u$ with $\psi_{u,t}=U_{u,t}\varphi$ bounded in $H^{r+1}$, so $\|U_{0,t}\varphi-\varphi\|_{H^r}\le Ct\|\varphi\|_{H^{r+1}}$. Substituting into \eqref{eq:cov} yields, for $\varphi,\psi\in H^{r+1}$ and as $s,t\downarrow0$,
\[
\Cov\big(\langle\eta_t,\varphi\rangle,\langle\eta_s,\psi\rangle\big)=\Cov_{\mu_0}(\varphi,\psi)+O(t+s).
\]
Thus the short-time covariance is the initial sampling covariance transported infinitesimally by the linearized attention dynamics.

\subsection{Long-time covariance}

For a fixed horizon $T$ the covariance at all times is given by \eqref{eq:cov}. If the coefficients and the mean-field trajectory admit a limit as $t\to\infty$ and the backward propagators converge in a suitable operator topology, one may define $C_\infty(\varphi,\psi)=\lim_{s,t\to\infty}\{\mu_0((U_{0,t}\varphi)(U_{0,s}\psi))-\mu_0(U_{0,t}\varphi)\mu_0(U_{0,s}\psi)\}$ provided it exists. Such convergence is not automatic: clustering or synchronization can contract directions, while neutral directions associated with conserved quantities may persist. A stationary long-time covariance therefore requires additional spectral or stability assumptions and is not asserted by Theorem~\ref{thm:main}.

\begin{remark}[No additional temporal white noise]
Equation \eqref{eq:lin} contains no martingale forcing term. This is not an omission: the particle dynamics \eqref{eq:particles} are deterministic once the initial embeddings are sampled. In a model with Brownian perturbations, dropout noise idealized as independent innovations, stochastic gradient updates, or random weights refreshed during depth evolution, an additional noise term could appear; its covariance would have to be derived from that separate mechanism.
\end{remark}

\subsection{Finite-dimensional observables}

Let $\varphi_1,\dots,\varphi_k\in H^{r+1}$. Then
\[
\Big(\sqrt N\big(\mu^N_t(\varphi_j)-\mu_t(\varphi_j)\big)\Big)_{j\le k}\Rightarrow\mathcal N_k(0,\Sigma_t),\qquad
(\Sigma_t)_{ij}=\mu_0\big((U_{0,t}\varphi_i)(U_{0,t}\varphi_j)\big)-\mu_0(U_{0,t}\varphi_i)\mu_0(U_{0,t}\varphi_j),
\]
because pairing with $\varphi_j$ is continuous on $H^{-(r+1)}$. This gives asymptotic confidence regions for smooth aggregate statistics of token embeddings within the idealized model; it does not directly give uncertainty intervals for next-token probabilities unless the readout map is included and its regularity checked.

\section{Two benchmark regimes and structural checks}

\subsection{Constant-score attention}

For $\beta=0$ the weights do not depend on the query and key variables: $\kappa_t\equiv1$, $\mathcal Z_t[\mu]\equiv1$, and $m_t[\mu](x)=V_t\bar y_\mu$ with $\bar y_\mu=\int y\,\mu(\dd y)$. Hence $b_t[\mu](x)=\Pi_xV_t\bar y_\mu$ and, for zero-mass $\nu$, $Db_t[\mu](\nu)(x)=\Pi_xV_t\int y\,\nu(\dd y)$. Specializing \eqref{eq:B} (here $\kappa_t/\mathcal Z_t=1$ and $v_t(y)-m_t=V_t(y-\bar y_{\mu_t})$),
\[
(B_t\varphi)(y)=\Pi_yV_t\bar y_{\mu_t}\cdot\nabla\varphi(y)+\int\mu_t(\dd x)\,\nabla\varphi(x)\cdot\Pi_xV_t\,(y-\bar y_{\mu_t}).
\]
Even for constant scores the fluctuation dynamics are not merely passive transport: a perturbation of the empirical mean changes the velocity field at every particle location. The nonlocal term does not disappear when the weights cease to depend on the states; it reduces to the response of the global value average. (Dropping the constant $-\bar y_{\mu_t}$ in the last factor changes $B_t\varphi$ by a $y$-independent function, which is annihilated by zero-mass perturbations.)

\subsection{Rotationally invariant equilibrium}

Consider $Q_t=K_t=V_t=\Id$ and $\mu_0$ uniform on $\Sph$. For fixed $x$, rotational invariance about the axis $x$ shows that $\int e^{\beta x\cdot y}y\,\mu_0(\dd y)$ is parallel to $x$, and so is $m[\mu_0](x)$. Hence $\Pi_xm[\mu_0](x)=0$ and the uniform measure is a stationary solution. In that case $b_t[\mu_t]\equiv0$ and the first term of \eqref{eq:B} vanishes, so $B_t$ reduces to the nonlocal term, a bounded operator on $H^{r+1}$ (Lemma~\ref{lem:B}); the propagator $U_{s,t}$ is time-homogeneous if the coefficients are time-independent, and the covariance can be studied through the spectrum of $B$. The theorem then describes the first-order response of a randomly sampled cloud around the isotropic state. Whether covariance components decay or persist depends on whether the linearized operator has contracting or neutral modes; this requires a spectral analysis of $B$ on the zero-mass distribution space and is not implied by finite-horizon well-posedness. (Related perturbative analyses of the mean-field equation around the uniform initialization appear in~\cite{BPA}.)

\subsection{Checks on the fluctuation operator}

Formula \eqref{eq:B} has three structural properties. It annihilates constants (conservation of mass). It is linear in the test function. Its nonlocal term is centered with respect to the attention distribution: for each $x$, $\int\kappa_t(x,y)(v_t(y)-m_t[\mu_t](x))\mu_t(\dd y)=0$, the infinitesimal analogue of the normalization of attention weights; this centering is the reason the denominator correction is indispensable.

\section{Discussion and extensions}

\subsection{Relation to the mean-field Transformer literature}

The particle viewpoint of self-attention and its continuum transport equation are analyzed in~\cite{GLPR}, which focuses on well-posedness of the flow map and on long-time clustering, and in~\cite{BPA}, which studies metastable clustering by perturbation around the uniform initialization. The present paper addresses a different asymptotic question: the $N^{-1/2}$ random discrepancy generated by sampling the initial token population. The explicit linear response operator \eqref{eq:B}, including the derivative of the normalized attention weights, is the central new object.

\subsection{Why the result is not a theorem for every LLM}

The model isolates a single-head, continuous-depth self-attention mechanism with a spherical state constraint and deterministic bounded matrices. Practical architectures contain multiple heads, residual streams, positional encodings, layer normalization, feed-forward maps, causal masks, token-dependent inputs, and trained or data-dependent weights. Some of these can be incorporated by enlarging the state space or composing smooth maps, but each changes the derivative operator and may alter the hypotheses. In particular, causal masking can destroy the symmetric interaction structure, while positional encodings may require augmenting the particle state with a deterministic coordinate.

\subsection{Neural tangent kernel limits are a separate asymptotic regime}

A neural tangent kernel (NTK) analysis~\cite{JGH} studies a network whose parameters are randomly initialized and whose width tends to infinity. A law of large numbers may yield a deterministic infinite-width kernel, and a separate central limit theorem may describe fluctuations of the empirical kernel or of the network output. Such fluctuations are not the same as the empirical-measure fluctuations proved here. For attention layers in particular, Hron et al.~\cite{HBSN} show that single-head attention induces non-Gaussian behaviour at infinite width, whereas multi-head attention behaves as a Gaussian process as the number of heads tends to infinity; the relevant limit there is in the number of heads, not in the number of tokens.

For the particle-system theorem, $Q_t,K_t,V_t$ are deterministic and the only randomness is the initial token sample. If these matrices are themselves generated by finite-width random networks, their fluctuations interact with the attention weights and with one another. A correct NTK fluctuation theorem would require a joint limit for the random feature maps, the query--key score process, the value map and the induced attention kernel; convergence of the NTK to a deterministic kernel does not by itself imply a Gaussian fluctuation theorem for the trained Transformer output.

\subsection{Multiple heads and compositional architectures}

For finitely many attention heads one may enlarge the velocity to a sum of head-specific normalized attention fields; if each head satisfies the uniform bounds of Lemma~\ref{lem:uniform}, the derivative is the sum of the head derivatives. A finite composition of residual blocks can be treated by augmenting the time variable or iterating the fluctuation map across layers. The principal difficulty is uniform control of the derivatives as the number of layers grows; the present theorem assumes a fixed finite horizon and gives no estimate uniform in depth.

\subsection{Other methods and extensions}

Since $\mu^N_t=S_t(\mu^N_0)$ for the solution map $S_t$ of \eqref{eq:MF}, the theorem can alternatively be derived from a functional delta method~\cite{VdV} once $S_t$ is shown differentiable; results of this type for non-linear functionals of empirical measures are in~\cite{JTse}. We have preferred the direct route through \eqref{eq:etaN} because it exhibits the operator $B_t$ and the covariance formula explicitly.

\paragraph{Long memory and non-Gaussian limits.}
The Gaussian limit comes from independent initial embeddings and a smooth deterministic map of their empirical measure. Long-range dependence in the initial token sequence changes the initial fluctuation theorem: depending on the dependence structure and the Hermite rank or spectral behaviour, the limiting field may be non-Gaussian or require a different normalization. The deterministic linearized evolution would still propagate any admissible initial limit, but the limit need not be Gaussian.

\paragraph{Multimodal systems.}
A multimodal architecture may involve several interacting species (text, image patches, audio segments). A natural extension is a vector of empirical measures with cross-attention kernels between species; the derivative becomes a block operator and the limit a vector-valued Gaussian distribution under independent or suitably dependent initial sampling. More complicated interactions in high-dimensional multimodal limits are beyond the scope of this article.

\section{Conclusion}

We have formulated and proved a functional central limit theorem for a mean-field model of Transformer self-attention. The finite system is an interacting particle system on the sphere whose empirical measure solves a nonlinear continuity equation. The normalized exponential attention map is differentiable with respect to the population measure, with an explicit quotient-rule derivative that produces a linear nonlocal fluctuation operator. For the exponential kernel, uniform bounds, a global Lipschitz stability estimate in $H^{-r}$, a quadratic remainder bound, tightness and uniqueness all hold without further assumption, so that the empirical-measure error is of order $N^{-1/2}$ and the fluctuation sequence converges to the unique solution of the linear equation, a deterministic linear image of the initial empirical-measure Gaussian field.

The theorem identifies the joint space--time covariance of all smooth aggregate observables through a backward evolution operator, and clarifies the source of randomness: in the deterministic particle model, Gaussian fluctuations are inherited from the random initial empirical measure and propagated by the attention dynamics, with no additional temporal white noise. The framework is a starting point for more general attention architectures, random parameterizations, long-memory initializations and multimodal particle systems.\\

Acknowledgements and statement on the use of artificial intelligence: During the preparation of this manuscript, the author used several AI-assisted tools, including OpenAI ChatGPT, OpenAI Codex, Anthropic Claude, and DeepSeek-R1, as auxiliary research and writing tools.

These tools were used for mathematical discussion, exploration and refinement of proof strategies, examination of mathematical arguments, development of possible extensions, and improvement of the organization and exposition of the manuscript. They also assisted with language editing and clarification of technical explanations.

The AI-generated suggestions and outputs were critically evaluated, selectively revised, or discarded by the author. No AI system is responsible for the mathematical results or their validity. The author has reviewed the final manuscript and takes full responsibility for its mathematical correctness, originality, references, and overall content.

\appendix

\section{An expanded quotient calculation}

Let $A=\mathcal A_t[\mu](x)$, $Z=\mathcal Z_t[\mu](x)$, $a=\mathcal A_t[\nu](x)$, $z=\mathcal Z_t[\nu](x)$. For $\varepsilon$ with $Z+\varepsilon z\ne0$,
\[
\frac{A+\varepsilon a}{Z+\varepsilon z}=\frac AZ+\varepsilon\frac{aZ-Az}{Z^2}-\varepsilon^2\frac{z\,(aZ-Az)}{Z^2(Z+\varepsilon z)}.
\]
The coefficient of $\varepsilon$ is exactly \eqref{eq:Dm}, and the last term is quadratic and uniformly controlled because $Z$ and $Z+\varepsilon z$ are bounded below by $\underline\kappa$ when $\mu$ and $\mu+\varepsilon\nu$ are probability measures. This is the algebraic core of the remainder estimate (Lemma~\ref{lem:uniform}(d)).

\section{A direct derivation of the fluctuation operator}

Starting from $F_t(\mu)(\varphi)=\int\mu(\dd x)\,\nabla\varphi(x)\cdot\Pi_xm_t[\mu](x)$, replace $\mu$ by $\mu+\varepsilon\nu$. The derivative of the outer measure contributes $\int\nu(\dd x)\,b_t[\mu](x)\cdot\nabla\varphi(x)$. The derivative of the normalized attention average contributes
\[
\int\mu(\dd x)\,\nabla\varphi(x)\cdot\Pi_x\frac{\int\kappa_t(x,y)(v_t(y)-m_t[\mu](x))\,\nu(\dd y)}{\mathcal Z_t[\mu](x)}.
\]
Interchanging the $x$ and $y$ integrals (Fubini, the integrands being bounded) gives $\int\nu(\dd y)(B_t\varphi)(y)$ with $B_t$ as in \eqref{eq:B}. This also shows why the derivative is nonlocal although the particle equation is an ordinary differential equation in the particle coordinates.

\section{Proof architecture and dependencies}

The initial empirical-measure CLT supplies tightness at time zero. Lagrangian stability of the nonlinear flow in $H^{-r}$ (Proposition~\ref{prop:stab}) propagates the $N^{-1/2}$ scale deterministically. Differentiability of the normalized attention map yields the linearized equation and the quadratic remainder. The remainder estimate and the transport bounds yield tightness of the full fluctuation paths. Identification shows that all limits solve the same linear equation, and the backward equation gives uniqueness and the covariance formula. A new architecture changes the derivative and the estimates of Lemma~\ref{lem:uniform}, but the probabilistic structure of the proof can remain the same.

\end{document}